\documentclass{amsart}
\usepackage{amsfonts,amsmath,amssymb,mathrsfs,array}
\usepackage[english]{babel}
\usepackage[colorlinks=true]{hyperref}
\newtheorem{thm}{Theorem}[section]
\newtheorem{lem}[thm]{Lemma}

\newtheorem{proposition}[thm]{Proposition}

\newtheorem{corollary}[thm]{Corollary}
\theoremstyle{definition}
\newtheorem{definition}[thm]{Definition}

\newtheorem{remark}[thm]{Remark}
\numberwithin{equation}{section}

\begin{document}
\title[The fine spectrum of the Hilbert transform]
{The fine spectrum of the Hilbert transform\\ on symmetric spaces}

\author[B. Ozbekbay]{B. Ozbekbay}
\address{Al-Farabi Kazakh National University, 050040 Almaty, Kazakhstan;
and Institute of Mathematics and Mathematical Modeling,
050010 Almaty, Kazakhstan}
\email{ozbekbay.b00@gmail.com}

\author[K. Tulenov]{K. Tulenov}
\address{Institute of Mathematics and Mathematical Modeling,
050010 Almaty, Kazakhstan; and School of Mathematics and Statistics,
University of New South Wales, Kensington, NSW 2052, Australia}
\email{kanat.tulenov@unsw.edu.au}

\date{}

\begin{abstract}
We determine the spectrum of the Hilbert transform acting on symmetric Banach function spaces over $(-1,1)$ and $(0,\infty)$. For the finite Hilbert transform we prove that the spectral inclusion obtained by Curbera, Okada and Ricker is an equality, allowing the two Boyd indices to be different.  On the half-line we obtain an explicit resolvent and identify the spectrum as the closure of the image of the Boyd strip under $z\to\coth(i\pi z)$. Both spectral formulas hold without a separability assumption. We also describe the eigenfunctions on the two intervals and determine the point, residual and continuous spectra when the norm is order continuous. On the half-line we obtain the fine spectra of all Lorentz spaces $L_{p,q}$, $1<p<\infty$, $1\le q\le\infty$, including the weak spaces.
\end{abstract}
\maketitle
\setlength{\abovedisplayskip}{5pt plus 2pt minus 2pt}
\setlength{\belowdisplayskip}{\abovedisplayskip}

\section{Introduction}

The problem of inverting the finite Hilbert transform arises in the study
of singular integral equations, in particular in the classical airfoil
equation. An important contribution to this problem was made by
Tricomi~\cite{Tricomi}. For the history of the subject and its connections
with integral geometry we refer the reader to \cite{CORSurvey,King}.
The kernel of the finite transform already illustrates the dependence
on the underlying function space. Indeed,
\[
 \operatorname{p.v.}\int_{-1}^{1}\frac{\mathrm{d}y}{(y-x)\sqrt{1-y^2}}=0,
 \qquad -1<x<1.
\]
The function $(1-x^2)^{-1/2}$ belongs to $L_p(-1,1)$ for $1\le p<2$.
At $p=2$ its square ceases to be integrable at both endpoints.
The spectral problem asks how this dependence on the space changes
when the homogeneous equation is considered at an arbitrary complex
parameter $\lambda$.

Let $\mathcal{I}=(-1,1)$ and $\mathbb{R}_+=(0,\infty)$. We consider the operators
\begin{equation}\label{eq:TS}
 \begin{aligned}
 (Tf)(x)&=\frac{1}{\pi i}\operatorname{p.v.}\int_{-1}^1\frac{f(y)}{y-x}\,\mathrm{d}y,
       &&x\in \mathcal{I},\\
 (Sf)(x)&=\frac{1}{\pi i}\operatorname{p.v.}\int_0^\infty\frac{f(y)}{y-x}\,\mathrm{d}y,
       &&x\in\mathbb{R}_+ .
 \end{aligned}
\end{equation}
Here $\operatorname{p.v.}$ stands for the Cauchy principal value. We denote by $T_X$
and $S_E$ the operators in \eqref{eq:TS} acting on $X(\mathcal{I})$ and
$E(\mathbb{R}_+)$, respectively. On Lorentz spaces we write $T_{p,q}$ and
$S_{p,q}$, and on Lebesgue spaces we write $T_p$ and $S_p$. We use
the order $y-x$ in both denominators, as in the resolvent formula
of \cite[Theorem~3.1]{ATO}.

In his work on singular integral equations, Widom~\cite{Widom}
determined the spectrum of the finite Hilbert transform on $L_p(\mathcal{I})$,
$1<p<\infty$, and described its point, residual and continuous parts.
The eigenfunctions were identified by J\"orgens~\cite[Theorem~13.9]{Jorgens}.
The dependence on the interval of integration is particularly striking
for $p=4$. With the above normalization one has
\begin{equation}\label{eq:opening}
 \sigma(T_4)=\{\lambda\in\mathbb{C}:|\lambda|\le1\},\qquad
 \sigma(S_4)=\{\lambda\in\mathbb{C}:|\lambda|=1,\ \Im\lambda\le0\}.
\end{equation}
The half-line result is also due to Widom. Rooney~\cite{Rooney} obtained
the corresponding circular arcs for power-weighted Lebesgue spaces by
means of Mellin multipliers. On the whole real line, the normalized
Hilbert transform is an involution and its spectrum consists of the
two points $-1$ and $1$ under the usual non-triviality assumption on
the Boyd indices. See \cite[Theorems~8 and~9]{Valente}.

The work of Boyd~\cite{Boyd,BoydInterp} provides a natural setting for
studying these questions in symmetric spaces. For example, the two Boyd
indices of each Lorentz space $L_{p,q}$, $1<p<\infty$, are equal to
$1/p$. Membership of the power $t^{-1/p}$ also depends on $q$. On $(0,1)$ this function belongs to
$L_{p,\infty}$ and fails to belong to any $L_{p,q}$ with $q<\infty$.
The distinction affects the spectral type of boundary points. For the
relation between dilation indices and indices defined by inclusions of
function spaces we refer to \cite{BS,CKS}. Related Fredholm questions
for singular integral operators with piecewise continuous coefficients
in reflexive symmetric spaces were investigated by
Karlovich~\cite{Karlovich98,Karlovich02}.

Curbera, Okada and Ricker studied inversion and extension of the finite
Hilbert transform in \cite{CORInv}. In their subsequent paper \cite{COR}
they gave criteria for the point and residual spectra and determined
the fine spectra for a large class of symmetric spaces. In particular,
writing $\mathcal R_p=\sigma(T_p)$, they proved that for a separable symmetric space $X$ with non-trivial Boyd
indices $\alpha_X\le\beta_X$,
\begin{equation}\label{eq:COR-inclusion}
 \sigma(T_X)\subseteq
 \mathcal R_{1/\alpha_X}\cup\mathcal R_{1/\beta_X}
\end{equation}
(see \cite[Proposition~7.1]{COR} and \cite[Section~8, (8.6)]{CORSurvey}).
When the indices coincide they obtained equality and a complete
description of the fine spectra \cite[Theorem~7.2]{COR}. Further cases
involving additional interpolation hypotheses were treated in
\cite[Theorems~7.7 and~7.9]{COR}.

The first question we address is whether equality in
\eqref{eq:COR-inclusion} persists when $\alpha_X<\beta_X$. In
Theorem~\ref{thm:finite} we give an affirmative answer for every
symmetric Banach function space with the Fatou property and non-trivial
Boyd indices. This includes non-separable spaces. The main point is to
deduce a restriction on \emph{both} Boyd indices from the invertibility
of $\lambda I-T_X$. To this end we first identify the inverse on test
functions with the inverse on $L_2(\mathcal{I})$. After removing a unimodular
factor, we subtract $T$ from a weighted finite Hilbert transform.
Multiplication of the difference by $\pi i$ yields a positive kernel. Near one endpoint it controls
contractions and near the other it controls expansions. Applying the
estimates to all non-negative decreasing functions recovers the operator
norms of the dilations.

On the half-line the problem has a different form. The spectra of the
Hilbert transform on Lorentz spaces were studied by Akhymbek, Tulenov
and Ozbekbay~\cite{ATO}. For a general symmetric space $E$ we show that
the full interval $[\alpha_E,\beta_E]$ enters the answer. More precisely,
if $F(z)=\coth(i\pi z)$, then
\[
 \sigma(S_E)=\overline{\{F(z):\alpha_E\le\Re z\le\beta_E\}}.
\]
The connection with Mellin convolution goes back to the classical
theory of convolution spectra (see \cite{BoydConv,Rooney}). Here the
kernel has a principal value singularity. To prove the reverse spectral
inclusion we factor $S_E-F(z) I$ through $A_E-z I$, where
$A_E f=-xf'$ on its maximal domain. This allows us to apply the
theorem of Arendt and de Pagter~\cite[Theorem~4.2]{AdP} even when the
dilations fail to be strongly continuous. For the complementary inclusion we construct the inverse in
Theorem~\ref{thm:half} by means of a weighted Hilbert transform.

Finally, the change of variable $x=(t-1)/(t+1)$ relates the eigenvalue
equations on the two intervals. We show that every half-line
eigenfunction becomes a finite-interval eigenfunction in some $L_r(\mathcal{I})$,
$r>1$. J\"orgens' theorem then reduces both eigenvalue problems to
membership tests for powers. We combine these tests with duality to
determine the fine spectra for spaces with order continuous norm.
In particular, two reflexive symmetric spaces on the half-line can
have the closed unit disk as spectrum, with every interior point an
eigenvalue on one space and a residual spectral value on the other.
For the weak Lorentz spaces we use a sequence of functions supported
on disjoint intervals to settle the spectral type of the two endpoints.

\section{Preliminaries}\label{sec:prelim}
\subsection{Symmetric Banach function spaces}

Let $\Omega$ be an interval with Lebesgue measure $\mu$ and let
$0<l=\mu(\Omega)\le\infty$. We identify measurable complex-valued functions
which agree almost everywhere. For such a function $f$ we set
\[
 \mu_f(v)=\mu\{x\in\Omega:|f(x)|>v\},\qquad
 f^*(t)=\inf\{v\ge0:\mu_f(v)\le t\},\quad 0<t<l .
\]
Here $\mu_f$ is the distribution function and $f^*$ is the decreasing rearrangement
of $f$.

\begin{definition}\label{def:sym}
A Banach function space $Y=Y(\Omega)$ is called \emph{symmetric} if,
whenever $f\in Y$ and $g^*\le f^*$, we have $g\in Y$ and
$\lVert g\rVert_Y\le\lVert f\rVert_Y$. We say that $Y$ has the \emph{Fatou property}
if $0\le f_n\uparrow f$ almost everywhere and
$\sup_n\lVert f_n\rVert_Y<\infty$ imply $f\in Y$ and
$\lVert f_n\rVert_Y\uparrow\lVert f\rVert_Y$. The norm is \emph{order continuous} if
$0\le f_n\le f\in Y$ and $f_n\downarrow0$ almost everywhere imply
$\lVert f_n\rVert_Y\to0$.
\end{definition}

We use the terms symmetric and rearrangement-invariant interchangeably.
Throughout, the symmetric Banach function spaces under consideration
have the Fatou property. We denote the representation of $Y$ on $(0,l)$
by $\overline Y$, so that $\lVert f\rVert_Y=\lVert f^*\rVert_{\overline Y}$.
The associate space $Y'$ consists of the measurable functions $g$ for which
\[
 \lVert g\rVert_{Y'}=\sup_{\lVert f\rVert_Y\le1}\int_\Omega |f(x)g(x)|\,\mathrm{d}x<\infty.
\]
The Fatou property yields $Y=Y''$ isometrically. When $Y$ has order
continuous norm, $Y'$ represents the whole Banach dual $Y^*$ via the
complex bilinear pairing $\langle f,g\rangle=\int_\Omega fg$.
For these facts and the representation theorem for symmetric spaces
we refer to \cite[Chapters~I and~II]{BS}.

An important class of examples is provided by the Lorentz spaces
$L_{p,q}(\Omega)$, $1<p<\infty$, $1\le q\le\infty$. Their defining
functionals are
\begin{equation}\label{eq:lorentz}
 \lVert f\rVert_{L_{p,q}}=
 \begin{cases}
 \displaystyle\left(\int_0^l
       (t^{1/p}f^*(t))^q\,\frac{\mathrm{d}t}{t}\right)^{1/q},
                                   & 1\le q<\infty,\\[2mm]
 \displaystyle\sup_{0<t<l}t^{1/p}f^*(t), & q=\infty.
 \end{cases}
\end{equation}
For a Banach function norm one may replace $f^*(t)$ by
$t^{-1}\int_0^tf^*(s)\,\mathrm{d}s$. The resulting norm is equivalent to
\eqref{eq:lorentz} by Hardy's inequality. Equivalent norms preserve
the spectrum, the three spectral parts used below and the Boyd indices.

\subsection{Dilation operators and Boyd indices}
Following \cite[Section~2]{ATO}, we denote the dilation operator by $E_s$.
For $s>0$ and $g$ on $(0,l)$ we put
\[
 (E_s g)(t)=
 \begin{cases}
 g(st),&0<t<l,\quad st<l,\\
 0,&0<t<l,\quad st\ge l,
 \end{cases}
 \qquad h(s;Y)=\lVert E_s\rVert_{\overline Y\to\overline Y}.
\]
In particular, on $\mathbb{R}_+$ one has $(E_sg)(t)=g(st)$ and
$h(s;L_{p,q}(\mathbb{R}_+))=s^{-1/p}$. With this convention the lower and
upper Boyd indices are
\begin{equation}\label{eq:Boyd}
 \alpha_Y=\lim_{s\to\infty}\frac{\log h(s;Y)}{\log(1/s)},
 \qquad
 \beta_Y=\lim_{s\downarrow0}\frac{\log h(s;Y)}{\log(1/s)}.
\end{equation}
The limits exist and $0\le\alpha_Y\le\beta_Y\le1$. We assume throughout
that the indices are \emph{non-trivial}, i.e.,
\begin{equation}\label{eq:nt}
                   0<\alpha_Y\le\beta_Y<1 .
\end{equation}
Recall also that $\alpha_{Y'}=1-\beta_Y$ and
$\beta_{Y'}=1-\alpha_Y$. See \cite[Chapter~III]{BS}.

\begin{lem}\label{lem:dil}
For $0<l\le\infty$ and $s>0$ we have
\[
 h(s;Y)=\sup\{\lVert E_s g\rVert_{\overline Y}:g\ge0\text{ decreasing},
                         \ \lVert g\rVert_{\overline Y}\le1\}.
\]
\end{lem}
\begin{proof}
For $v>0$, a change of variable gives
\begin{align*}
 \mu_{E_s f}(v)
 &=s^{-1}\mu\{u\in(0,\min\{l,sl\}):|f(u)|>v\}\\
 &\le\min\{l,s^{-1}\mu_f(v)\}=\mu_{E_s(f^*)}(v).
\end{align*}
Hence $(E_s f)^*\le E_s(f^*)$. The conclusion follows from symmetry
and the equality $\lVert f^*\rVert_{\overline Y}=\lVert f\rVert_{\overline Y}$
for $f\in\overline Y$.
\end{proof}

We shall use Boyd's interpolation theorem
\cite{BoydInterp,BS} in the following form. If
\begin{equation}\label{eq:pq}
       1<p<q<\infty,\qquad 1/q<\alpha_Y\le\beta_Y<1/p,
\end{equation}
then
\begin{equation}\label{eq:emb}
        L_p\cap L_q\hookrightarrow Y\hookrightarrow L_p+L_q .
\end{equation}
Every linear operator on $L_p+L_q$ bounded on each of $L_p$ and $L_q$
leaves $Y$ invariant and is bounded on $Y$. On a finite interval
\eqref{eq:emb} reads $L_q\hookrightarrow Y\hookrightarrow L_p$.
By the classical $L_p$ theorem for the Hilbert transform, extension
by zero and restriction give compatible bounded operators in
\eqref{eq:TS} on the two Lebesgue spaces. Their restrictions to $X(\mathcal{I})$
and $E(\mathbb{R}_+)$ are denoted by $T_X$ and $S_E$, respectively
(see also \cite{Boyd}). Indeed the principal value for a sum is the
sum of the two principal values at every point where both exist.
This construction will allow us to use density in $L_p+L_q$ even in
cases where smooth functions are not dense in the given symmetric space.

\subsection{Spectral parameters}
For Banach spaces $Y,Z$ we write $L(Y,Z)$ for the space of bounded
linear operators from $Y$ into $Z$ and $L(Y)=L(Y,Y)$. We denote the
identity operator by $I$. For $B\in L(Y)$ we write $\rho(B)$ for its resolvent
set, $\sigma(B)=\mathbb{C}\setminus\rho(B)$ and
$R(\lambda,B)=(\lambda I-B)^{-1}$ for $\lambda\in\rho(B)$.
For $\lambda\ne\pm1$ put
\begin{equation}\label{eq:theta}
 q(\lambda)=\frac{\lambda+1}{\lambda-1},\qquad
 \theta(\lambda)=\frac{1}{2\pi}\operatorname{Arg}_+q(\lambda),\qquad
 \kappa(\lambda)=\min\{\theta(\lambda),1-\theta(\lambda)\},
\end{equation}
where $0\le\operatorname{Arg}_+<2\pi$. Equivalently,
$\kappa(\lambda)=|\operatorname{Arg} q(\lambda)|/(2\pi)$ for
$-\pi<\operatorname{Arg}\le\pi$. In particular, $\theta=0$ on the two real rays
outside $[-1,1]$ and $\theta=\kappa=1/2$ on $(-1,1)$.

For $z\notin\mathbb Z$, let
\begin{equation}\label{eq:F}
 F(z)=\coth(i\pi z)=-i\cot(\pi z)
      =\frac{e^{2\pi iz}+1}{e^{2\pi iz}-1}.
\end{equation}
Put $\mathcal{A}=\mathbb{C}\setminus\big((-\infty,-1]\cup[1,\infty)\big)$.
Since $q(F(z))=e^{2\pi iz}$, the restriction of $F$ to
$0<\Re z<1$ is a bijection onto $\mathcal{A}$. Its inverse is
\begin{equation}\label{eq:zlambda}
 z_\lambda=\theta(\lambda)-\frac{i}{2\pi}\log|q(\lambda)|,
                   \qquad \lambda\in\mathcal{A} .
\end{equation}
For $0<a\le b<1$ and $0<d\le1/2$, let
\begin{gather}
 \Gamma_{[a,b]}=\{\lambda\ne\pm1:a\le\theta(\lambda)\le b\},\qquad
 \overline{\Gamma}_{[a,b]}=\Gamma_{[a,b]}\cup\{-1,1\},
                                         \label{eq:gamma}\\
 \mathcal L_d=\overline{\Gamma}_{[d,1-d]}
       =\{-1,1\}\cup\{\lambda\ne\pm1:\kappa(\lambda)\ge d\}.
                                         \label{eq:lens}
\end{gather}
We abbreviate $\Gamma_{[a,a]}$ to $\Gamma_a$. The set
$\Gamma_{[a,b]}$ is the image of the strip $a\le\Re z\le b$ under $F$,
and $\overline{\Gamma}_{[a,b]}$ is its closure. Indeed, $F(c+it)$ tends uniformly in
$c\in[a,b]$ to $-1$ as $t\to+\infty$ and to $1$ as $t\to-\infty$.
In particular, $\overline{\Gamma}_{1/2}=\mathcal L_{1/2}=[-1,1]$.

\subsection{An integral identity and the weighted transform}
The following calculations will be used in the proofs of both spectral
formulas. They also fix the signs in the eigenvalue and resolvent
equations. For $w\in\mathbb{C}$ put
\begin{equation}\label{eq:Sw}
 S_w f(x)=\frac{1}{\pi i}\operatorname{p.v.}\int_0^\infty
           \left(\frac yx\right)^w\frac{f(y)}{y-x}\,\mathrm{d}y ,
 \qquad x>0,
\end{equation}
initially for $f\in C_c^\infty(\mathbb{R}_+)$. Powers of positive numbers
are taken with the real logarithm. In particular $S_0=S$.

\begin{lem}\label{lem:mellin}
If $0<\Re z<1$, then
\begin{equation}\label{eq:scalar}
 \frac{1}{\pi i}\operatorname{p.v.}\int_{\mathbb{R}}\frac{e^{zt}}{1-e^t}\,\mathrm{d}t
 =\frac{1}{\pi i}\operatorname{p.v.}\int_0^\infty\frac{s^{z-1}}{1-s}\,\mathrm{d}s=F(z).
\end{equation}
Consequently, for $x>0$,
\begin{equation}\label{eq:power}
 \frac{1}{\pi i}\operatorname{p.v.}\int_0^\infty\frac{y^{-z}}{y-x}\,\mathrm{d}y
                         =F(z)x^{-z}.
\end{equation}
\end{lem}
\begin{proof}
Substituting $s=e^t$ gives the first equality. Splitting the integral
at $1$ and replacing $s$ by $1/s$ in its second part, we obtain
\begin{align*}
 \operatorname{p.v.}\int_0^\infty\frac{s^{z-1}}{1-s}\,\mathrm{d}s
 &=\int_0^1\frac{s^{z-1}-s^{-z}}{1-s}\,\mathrm{d}s\\
 &=\sum_{n=0}^\infty\left(\frac{1}{n+z}-\frac{1}{n+1-z}\right)
 =\pi\cot(\pi z).
\end{align*}
In the second equality the partial sums of the geometric series are
multiplied by the difference $s^{z-1}-s^{-z}$. The quotient of this
difference by $1-s$ is bounded near $1$ and integrable near $0$.
Dominated convergence therefore applies. The last equality is the
partial fraction expansion of the cotangent. Formula~\eqref{eq:power}
now follows by putting $s=x/y$.

For clarity, each of these substitutions has a non-zero derivative at
the pole. The lengths of the two deleted intervals after substitution
have ratio tending to $1$. For the singular term $c/t$ in a local
coordinate the resulting error is $c$ times the logarithm of this
ratio, which tends to zero. The same observation applies to the changes
of variable below on smooth test functions.
\end{proof}

\begin{lem}\label{lem:Lp}
Let $1<r<\infty$, $c=1/r$ and $c-1<\Re w<c$. Then $S_w$ is bounded
on $L_r(\mathbb{R}_+)$. If $w\ne0$ and $\lambda=F(w)$, then
\begin{equation}\label{eq:Lp-res}
 (\lambda I-S)(\lambda I+S_w)
 =(\lambda I+S_w)(\lambda I-S)=(\lambda^2-1) I
\end{equation}
on $L_r(\mathbb{R}_+)$.
\end{lem}
\begin{proof}
Subtracting $S$ from $S_w$ and putting $y=tx$, we obtain
\begin{equation}\label{eq:K}
 (S_w-S)f(x)=\frac{1}{\pi i}\int_0^\infty
        \psi_w(t) f(tx)\,\mathrm{d}t,\qquad
 \psi_w(t)=\frac{t^w-1}{t-1}.
\end{equation}
The value at $t=1$ is $w$. Minkowski's inequality bounds the norm of
the right-hand side by
$\pi^{-1}\lVert f\rVert_r\int_0^\infty|\psi_w(t)|t^{-c}\,\mathrm{d}t$.
This integral converges since $|\psi_w(t)|$ is bounded by a constant
times $1+t^{\Re w}$ near $0$ and by a constant times
$t^{-1}+t^{\Re w-1}$ near infinity. These estimates give absolute
convergence almost everywhere in \eqref{eq:K} for all $f\in L_r$.
They also show that the bounded realization is given by
\eqref{eq:Sw}.

Let $J_r:L_r(\mathbb{R}_+)\to L_r(\mathbb{R})$ be the surjective isometry
$(J_rf)(u)=e^{cu}f(e^u)$. Taking $x=e^u$ and $y=e^{u-t}$ gives
\[
 (J_r S_w J_r^{-1}g)(u)=\frac{1}{\pi i}\operatorname{p.v.}\int_{\mathbb{R}}
        \frac{e^{(c-w)t}}{1-e^t}\,g(u-t)\,\mathrm{d}t .
\]
With the Fourier transform
$\widehat g(\xi)=\int_{\mathbb{R}} e^{-i\xi u}g(u)\,\mathrm{d}u$,
Lemma~\ref{lem:mellin} gives the multipliers
\begin{equation}\label{eq:symbol}
 m_c(\xi)=F(c-i\xi),\qquad m_{c,w}(\xi)=F(c-w-i\xi)
\end{equation}
of $J_rSJ_r^{-1}$ and $J_r S_wJ_r^{-1}$, respectively. Indeed the two
kernels decay exponentially at both ends and, near zero, differ from
$-1/(\pi i t)$ by bounded functions. Thus the calculation first holds
as a Fourier transform of principal value distributions. The symbols
and all their derivatives are bounded on the real axis. Multiplication
by either symbol preserves the Schwartz class, on which we can therefore
compose the operators. Agreement there with the bounded operators follows
also by approximation by compactly supported smooth functions in the
Schwartz topology.

Now the subtraction formula for the hyperbolic cotangent gives
\[
 F(z-w)=\frac{1-F(z)F(w)}{F(z)-F(w)}.
\]
For $z=c-i\xi$ the denominator is non-zero because
$0<\Re(z-w)<1$. It follows that
\begin{equation}\label{eq:scalar-res}
        (\lambda-F(z))(\lambda+F(z-w))=\lambda^2-1 .
\end{equation}
Applying \eqref{eq:scalar-res} to \eqref{eq:symbol} proves both
identities on the Schwartz class in logarithmic coordinates.
Boundedness and density in $L_r(\mathbb{R})$ complete the proof.
\end{proof}

\section{The finite Hilbert transform}\label{sec:finite}

We now turn to the inclusion \eqref{eq:COR-inclusion}. Let $X=X(\mathcal{I})$
be a symmetric Banach function space with the Fatou property and
$0<\alpha_X\le\beta_X<1$. The following theorem shows that the
outermost of the two regions in that inclusion is filled by spectral
values, even when the two indices are distinct.

\begin{thm}\label{thm:finite}
Put $\delta_X=\min\{\alpha_X,1-\beta_X\}$. Then
\begin{equation}\label{eq:finite}
 \sigma(T_X)=\mathcal R_{1/\alpha_X}\cup\mathcal R_{1/\beta_X}
            =\mathcal L_{\delta_X}.
\end{equation}
In particular, every $\lambda\ne\pm1$ belongs to $\rho(T_X)$
if and only if $\kappa(\lambda)<\delta_X$.
\end{thm}

We first recall the classical facts about the finite Hilbert transform
which will be used in the proof. By Widom's theorem
\cite{Widom}, in the notation of \eqref{eq:lens},
\begin{equation}\label{eq:widom}
 \mathcal R_p=\mathcal L_{\min\{1/p,\,1-1/p\}},\qquad 1<p<\infty .
\end{equation}
For $\lambda\in\mathcal{A}$ put
\begin{equation}\label{eq:xi}
 \xi_\lambda(x)=(1+x)^{-z_\lambda}(1-x)^{z_\lambda-1},\qquad
 a_\lambda=\max\{\theta(\lambda),1-\theta(\lambda)\}
             =1-\kappa(\lambda).
\end{equation}
According to J\"orgens' theorem \cite[Theorem~13.9]{Jorgens}, every
non-zero solution of $Tf=\lambda f$ in $\bigcup_{r>1}L_r(\mathcal{I})$ corresponds
to some $\lambda\in\mathcal{A}$ and is a scalar multiple of $\xi_\lambda$.
Conversely, $\xi_\lambda$ is an eigenfunction in each $L_r(\mathcal{I})$ to which
it belongs. See also \cite[Theorems~1.1 and~1.2]{COR}. To compare the
logarithms used there with ours, observe that
\[
 \frac{1}{2\pi i}\operatorname{Log}\frac{1+\lambda}{1-\lambda}
     =z_\lambda-\frac12,\qquad
 \xi_\lambda(x)=\frac{1}{\sqrt{1-x^2}}
       \left(\frac{1-x}{1+x}\right)^{z_\lambda-1/2},
\]
where $\operatorname{Log}$ denotes the principal logarithm. On $(-1,0)$ the modulus
of $\xi_\lambda$ is comparable to $(1+x)^{-\theta(\lambda)}$, and
on $(0,1)$ it is comparable to $(1-x)^{-(1-\theta(\lambda))}$.
The larger exponent gives a lower bound on one half and bounds both
halves from above. Comparing distribution functions gives
\begin{equation}\label{eq:mu-xi}
        \xi_\lambda^*(t)\asymp t^{-a_\lambda},\qquad 0<t<2 ,
\end{equation}
as in \cite[formula~(3.4)]{COR}. Here $\asymp$ means equivalence up
to two strictly positive constants independent of $t$.

\subsection{A change of variable and the inverse on test functions}
The following change of variable is useful for both the resolvent
and the eigenvalue equation (cf.\ \cite[Section~4]{Rooney}).
Set
\begin{equation}\label{eq:U}
 \phi(t)=\frac{t-1}{t+1},\qquad
 (Uf)(t)=\frac{\sqrt2}{1+t}\,f(\phi(t)),\qquad t>0 .
\end{equation}
Since $\phi'(t)=2/(1+t)^2$, $U$ maps $L_2(\mathcal{I})$ unitarily onto
$L_2(\mathbb{R}_+)$. For $w\in\mathbb{C}$ write
\[
 b_w(x)=\left(\frac{1-x}{1+x}\right)^w,\qquad
 W_wf=b_w T(f/b_w),\qquad f\in C_c^\infty(\mathcal{I}).
\]
Using $\phi(v)-\phi(t)=2(v-t)/((1+v)(1+t))$, we have
\[
 \frac{\phi'(v)}{\phi(v)-\phi(t)}
       =\frac{1+t}{(1+v)(v-t)},\qquad b_w(\phi(t))=t^{-w}.
\]
Substitution in the principal value integral gives
\begin{equation}\label{eq:intertwine}
       UTf=SUf,\qquad UW_w f=S_w Uf,\qquad f\in C_c^\infty(\mathcal{I}).
\end{equation}
For $|\Re w|<1/2$ both identities extend to $L_2$ by
Lemma~\ref{lem:Lp}, with $W_w$ understood as its bounded extension.
In particular we have the following compatibility result.

\begin{lem}\label{lem:agree}
Let $\lambda\in\rho(T_X)\setminus[-1,1]$ and set
\[
        w_0=\frac{1}{2\pi i}\operatorname{Log} q(\lambda).
\]
Then $R(\lambda,T_X)f=R(\lambda,T_2)f$ for
$f\in C_c^\infty(\mathcal{I})$, and
\begin{equation}\label{eq:test}
 \lVert W_{w_0}f\rVert_X\le
 \big(|\lambda^2-1|\,\lVert R(\lambda,T_X)\rVert+|\lambda|\big)\lVert f\rVert_X .
\end{equation}
\end{lem}
\begin{proof}
We have $|\Re w_0|=\kappa(\lambda)<1/2$ and $F(w_0)=\lambda$.
Lemma~\ref{lem:Lp} with $r=2$ and \eqref{eq:intertwine} give
\begin{equation}\label{eq:L2}
       R(\lambda,T_2)=
       \frac{\lambda I+W_{w_0}}{\lambda^2-1}.
\end{equation}
Fix $f\in C_c^\infty(\mathcal{I})$ and put
$g_X=R(\lambda,T_X)f$, $g_2=R(\lambda,T_2)f$.
Choose $1<r<\min\{2,1/\beta_X\}$. By \eqref{eq:emb}, both
$g_X$ and $g_2$ belong to $L_r(\mathcal{I})$, where their difference satisfies
$T(g_X-g_2)=\lambda(g_X-g_2)$. If $\lambda\notin\mathcal{A}$ this forces
$g_X=g_2$. Otherwise J\"orgens' theorem yields
$g_X-g_2=c\xi_\lambda$ for some $c\in\mathbb{C}$.

Suppose that $c\ne0$. Since $\lambda\notin[-1,1]$, we have
$a_\lambda>1/2$. The rearrangement inequality for a sum gives
\[
 |c|\xi_\lambda^*(2t)
 \le g_X^*(t)+g_2^*(t)
 \le g_X^*(t)+t^{-1/2}\lVert g_2\rVert_2,\qquad 0<t<1 .
\]
By \eqref{eq:mu-xi}, there exist $c_1>0$ and $t_0>0$ such that
$g_X^*(t)\ge c_1t^{-a_\lambda}$ for $0<t<t_0$, since
$t^{a_\lambda-1/2}\lVert g_2\rVert_2\to0$. It follows that
$t^{-a_\lambda}\chi_{(0,t_0)}\in\overline{X}$, and the remaining part of this
power is bounded on $(t_0,2)$. Another application of \eqref{eq:mu-xi}
gives $\xi_\lambda\in X$. This contradicts the injectivity of
$\lambda I-T_X$. Thus $g_X=g_2$ and \eqref{eq:test} follows by solving
\eqref{eq:L2} for $W_{w_0}f$.
\end{proof}

\subsection{Estimates for the dilation norms}
We pass from $\mathcal{I}$ to $(0,1)$ by writing $x=2u-1$ and equip $(0,1)$
with the transported norm
\[
 \lVert g\rVert_{X_0}=\lVert \,x\mapsto g((1+x)/2)\,\rVert_X .
\]
The rearrangement of $x\mapsto g((1+x)/2)$ is $t\mapsto g^*(t/2)$
on $(0,2)$. Thus rescaling intertwines the two dilations of the same
parameter and $h(s;X_0)=h(s;X)$. The factor $2$ in the differential
cancels the factor $2$ in the denominator of $T$. In this subsection
$T$ consequently denotes the operator with kernel $1/(\pi i(v-u))$
on $(0,1)$. We use $W_w$ in the same coordinates, with
$B_w(u)=((1-u)/u)^w$ in place of $b_w$.

\begin{lem}\label{lem:positive}
Suppose that $0<a<1$ and that for some $M>0$ we have
\[
 \lVert W_a f\rVert_{X_0}\le M\lVert f\rVert_{X_0},\qquad f\in C_c^\infty(0,1).
\]
Then there is a constant $C$, depending only on $a$, $M$ and
$\lVert T_X\rVert$, such that
\begin{equation}\label{eq:twodil}
 h(s;X)\le Cs^{-a},\qquad h(1/s;X)\le Cs^{1-a},\qquad s\ge4 .
\end{equation}
In particular, $a\le\alpha_X$ and $\beta_X\le1-a$.
\end{lem}
\begin{proof}
For test functions the operator $K_a=\pi i(W_a-T)$ has kernel
\[
 k_a(u,v)=\frac{B_a(u)/B_a(v)-1}{v-u},\qquad 0<u,v<1,\quad u\ne v .
\]
The function $B_a$ is decreasing, so $k_a$ is non-negative on both
sides of the diagonal. The diagonal value obtained by continuity is
$-B_a'(u)/B_a(u)=a/(u(1-u))$. Hence
$K_af(u)=\int_0^1 k_a(u,v)f(v)\,\mathrm{d}v$ is an ordinary integral.

Let $c_a=1-2^{-a}$. For $v\ge2u$,
\[
 \frac{B_a(u)}{B_a(v)}
     =\left(\frac vu\frac{1-u}{1-v}\right)^a
     \ge(v/u)^a\ge2^a .
\]
It follows that $B_a(u)/B_a(v)-1\ge c_a(v/u)^a$, and $v-u\le v$.
Since $B_a(1-u)=1/B_a(u)$, we also have
$k_a(1-u,1-v)=k_a(v,u)$. Thus
\begin{align}
 k_a(u,v)&\ge c_a u^{-a}v^{a-1}, &&2u\le v<1,\label{eq:lbound1}\\
 k_a(1-u,1-v)&\ge c_a u^{a-1}v^{-a}, &&0<v\le u/2.\label{eq:lbound2}
\end{align}

Let $Jg(u)=g(1-u)$, an isometry of $X_0$. We claim that for each
decreasing $g\ge0$ in $X_0$,
\begin{equation}\label{eq:Kg}
 \max\{\lVert K_ag\rVert_{X_0},\lVert JK_aJg\rVert_{X_0}\}
       \le\pi(M+\lVert T_X\rVert)\lVert g\rVert_{X_0}.
\end{equation}
Here the two positive operators are defined by their integral kernels.
To justify the claim, extend $g$ by zero to the right of $1$. Choose
$\eta\ge0$ in $C_c^\infty(0,1)$ of integral one and cutoffs
$0\le\chi_n\uparrow1$ in $C_c^\infty(0,1)$. Put
\[
 g_n(u)=\chi_n(u)\int_0^1
             \eta(t)\min\{g(u+t/n),n\}\,\mathrm{d}t .
\]
These are smooth functions of compact support. Monotonicity of $g$
gives $0\le g_n\uparrow g$ at every continuity point of $g$, hence
almost everywhere. The test function bound applies to $g_n$ and $Jg_n$.
Monotone convergence in the two integrals followed by the Fatou property
of $X_0$ proves \eqref{eq:Kg}.

Fix $s\ge4$. If $u<1/s$, we may integrate \eqref{eq:lbound1} over
$su/2<v<su$. This gives
\begin{align*}
 K_ag(u)&\ge c_a u^{-a}g(su)\int_{su/2}^{su}v^{a-1}\,\mathrm{d}v\\
        &=\frac{c_a^2}{a}\,s^a(E_sg)(u).
\end{align*}
For $u\ge1/s$ the last expression vanishes. On the other hand, for
every $0<u<1$, \eqref{eq:lbound2} gives
\begin{align*}
 JK_aJg(u)&\ge c_a u^{a-1}g(u/s)
                        \int_{u/(2s)}^{u/s} v^{-a}\,\mathrm{d}v\\
        &=\frac{c_a(1-2^{a-1})}{1-a}\,s^{a-1}(E_{1/s}g)(u).
\end{align*}
Taking norms, using \eqref{eq:Kg}, and taking the supremum over all
such $g$ of norm at most one, we obtain \eqref{eq:twodil} by
Lemma~\ref{lem:dil}. Dividing the logarithms of these inequalities by
$-\log s$ and $\log s$, respectively, and then letting $s\to\infty$
gives $\alpha_X\ge a$ and $\beta_X\le1-a$.
\end{proof}

\begin{proof}[Proof of Theorem~\ref{thm:finite}]
By \eqref{eq:widom} the two sets on the right of
\eqref{eq:COR-inclusion} are nested. Their union is
$\mathcal L_{\delta_X}$, since the smallest of
$\alpha_X,1-\alpha_X,\beta_X,1-\beta_X$ is $\delta_X$.

Suppose first that $\lambda\notin\mathcal L_{\delta_X}$. Choose
$1<p<2<q<\infty$ so that
\[
 \kappa(\lambda)<1/q<\min\{\alpha_X,1/2\},\qquad
 \max\{\beta_X,1/2\}<1/p<1-\kappa(\lambda).
\]
Such a choice is possible by the strict inequality
$\kappa(\lambda)<\delta_X$. Formula~\eqref{eq:widom} places $\lambda$
in the resolvent sets on both $L_p(\mathcal{I})$ and $L_q(\mathcal{I})$. For $f\in L_q(\mathcal{I})$
the solution in $L_q$ is also a solution in $L_p$ and is unique there.
Thus the $L_p$ inverse is bounded on $L_q$. By \eqref{eq:pq} and
Boyd's theorem it maps $X$ boundedly into itself. Both inverse
identities hold on $X\subset L_p(\mathcal{I})$, proving the upper inclusion
without a separability assumption.

Conversely, let $\lambda\in\rho(T_X)$. We use the inclusion
$[-1,1]\subseteq\sigma(T_X)$, proved in
\cite[Corollary~5.4]{COR} for every symmetric space under consideration.
Write $a=\kappa(\lambda)$. If $a=0$ the desired strict inequality
is immediate. Otherwise put $w_0=\varepsilon a+i\tau$, where
$\varepsilon\in\{-1,1\}$ and $\tau\in\mathbb{R}$. By Lemma~\ref{lem:agree}
the operator $W_{w_0}$ is bounded on test functions in the norm of
$X_0$. If $M_\tau$ denotes multiplication by $B_{i\tau}$, then
\[
 W_{w_0}=M_\tau W_{\varepsilon a}M_{-\tau},\qquad
 JW_aJ=-W_{-a}.
\]
The second identity follows from $JTJ=-T$ and $B_a(1-u)=B_{-a}(u)$.
Both $M_\tau$ and $J$ are isometries preserving the test functions.
Consequently Lemma~\ref{lem:positive} applies to $W_a$, yielding
$a\le\delta_X$.

To see why the inequality is strict, suppose that
$a=\delta_X<1/2$. In the $q$-plane move $q(\lambda)$ along the circle
of radius $|q(\lambda)|$ slightly towards the negative real axis,
increasing the absolute value of its principal argument. Applying the
inverse map $\zeta\mapsto(\zeta+1)/(\zeta-1)$ gives points $\lambda_n$
tending to $\lambda$ for which $\kappa(\lambda_n)>\delta_X$.
The preceding argument places every $\lambda_n$ in $\sigma(T_X)$.
Closedness of the spectrum contradicts $\lambda\in\rho(T_X)$.
When $\delta_X=1/2$, equality would give $\lambda\in(-1,1)$, already
excluded. This proves \eqref{eq:finite}.
\end{proof}

\begin{remark}
The estimates in Lemma~\ref{lem:positive} hold for every non-negative
decreasing $g\in X_0$. Restricting the argument to characteristic
functions would yield estimates for the ratios of the fundamental
function $\varphi_{X_0}(t)=\lVert \chi_{(0,t)}\rVert_{X_0}$. The supremum in
Lemma~\ref{lem:dil} is exactly what is needed to recover the Boyd
indices in Theorem~\ref{thm:finite}.
\end{remark}

\section{The Hilbert transform on the positive half-axis}\label{sec:half}

Let $E=E(\mathbb{R}_+)$ be a symmetric Banach function space with the Fatou
property and non-trivial Boyd indices. In the notation of
\eqref{eq:gamma}, put
\begin{equation}\label{eq:setE}
 \Gamma_E=\Gamma_{[\alpha_E,\beta_E]},\qquad
 \overline{\Gamma}_E=\Gamma_E\cup\{-1,1\},\qquad \Lambda_E=\mathbb{C}\setminus\overline{\Gamma}_E.
\end{equation}
We denote by $S_{E,w}$ the weighted transform \eqref{eq:Sw} acting on
$E$ whenever the defining formula gives a bounded operator.
For equal indices the sets $\Gamma_E$, $\overline{\Gamma}_E$ and $\Lambda_E$
correspond to $\Gamma$, $\overline{\Gamma}$ and $\Lambda$ in
\cite[Section~3.1]{ATO}.

\begin{thm}\label{thm:half}
The spectrum of the Hilbert transform $S_E$ on $E(\mathbb{R}_+)$ is
\begin{equation}\label{eq:half}
 \sigma(S_E)=\overline{\Gamma}_E
  =\{-1,1\}\cup\left\{\lambda\ne\pm1:
  \alpha_E\le\frac{1}{2\pi}\operatorname{Arg}_+\frac{\lambda+1}{\lambda-1}
                      \le\beta_E\right\}.
\end{equation}
For $\lambda\in\Lambda_E$ the resolvent is given by
\begin{equation}\label{eq:SEinv}
 \begin{aligned}
 R(\lambda,S_E)f(x)
 &=\frac{1}{\lambda^2-1}\big(\lambda f(x)+S_{E,w(\lambda)}f(x)\big)\\
 &=\frac{1}{\lambda^2-1}\left(\lambda f(x)+
      \frac{1}{\pi i}\operatorname{p.v.}\int_0^\infty
      \left(\frac yx\right)^{w(\lambda)}\frac{f(y)}{y-x}\,\mathrm{d}y\right),
 \end{aligned}
\end{equation}
where $w(\lambda)$ is the holomorphic branch determined by
\begin{equation}\label{eq:w}
 w(\lambda)=\frac{1}{2\pi i}\log\frac{\lambda+1}{\lambda-1},
 \qquad \beta_E-1<\Re w(\lambda)<\alpha_E,\qquad w(\infty)=0 .
\end{equation}
\end{thm}

The strip in \eqref{eq:w} specifies the branch of the logarithm used
in the resolvent. The other strip, $\alpha_E\le\Re z\le\beta_E$,
describes the spectrum through $F$. We first explain the relation
between them.

\subsection{The resolvent set and the choice of the logarithm}
Put
\[
       \Sigma_E=\{w\in\mathbb{C}:w\ne0,\ \beta_E-1<\Re w<\alpha_E\}.
\]
For $\lambda\in\Lambda_E$ let $\theta=\theta(\lambda)$. A solution
of $e^{2\pi i w}=q(\lambda)$ in $\Sigma_E$ is given by
\begin{equation}\label{eq:branch}
 w(\lambda)=
 \begin{cases}
 \displaystyle\theta-\frac{i}{2\pi}\log|q(\lambda)|,
                  &0\le\theta<\alpha_E,\\[2mm]
 \displaystyle\theta-1-\frac{i}{2\pi}\log|q(\lambda)|,
                  &\beta_E<\theta<1.
 \end{cases}
\end{equation}
Indeed, in the second case subtracting one brings the real part into
$(\beta_E-1,0)$. The case $\theta=0$ covers all real $\lambda$ outside
$[-1,1]$. Any two solutions differ by an integer and the open strip has
width $1+\alpha_E-\beta_E\le1$. Thus the choice is unique. Conversely,
if $w\in\Sigma_E$, the fractional part of $\Re w$ lies outside
$[\alpha_E,\beta_E]$, so $F(w)\in\Lambda_E$. This proves that $F$
maps $\Sigma_E$ bijectively onto $\Lambda_E$. Since
$F'(w)=-i\pi/\sinh^2(i\pi w)$ does not vanish there, its inverse is
holomorphic. Near infinity the logarithm is the branch vanishing at
$q=1$, whence $w(\lambda)=1/(\pi i\lambda)+O(|\lambda|^{-2})$.

The following estimate allows us to integrate dilations pointwise.
In particular, no assumption about Bochner measurability of the
orbit in $E$ is needed.

\begin{lem}\label{lem:integral}
Let $a$ be a measurable scalar function and $s$ a positive measurable
function on an interval $J$. If
\[
                 M=\int_J |a(t)|h(s(t);E)\,\mathrm{d}t<\infty ,
\]
then $Kf(x)=\int_J a(t)f(s(t)x)\,\mathrm{d}t$ is absolutely convergent almost
everywhere for each $f\in E$ and $\lVert Kf\rVert_E\le M\lVert f\rVert_E$.
\end{lem}
\begin{proof}
Choose Borel representatives and let
$G(x)=\int_J |a(t)|\,|f(s(t)x)|\,\mathrm{d}t$. For $g\in E'$, Tonelli's theorem
and the definition of the associate norm give
\begin{align*}
 \int_0^\infty G(x)|g(x)|\,\mathrm{d}x
 &=\int_J |a(t)|\int_0^\infty |(E_{s(t)}f)(x)g(x)|\,\mathrm{d}x\,\mathrm{d}t\\
 &\le \lVert f\rVert_E\lVert g\rVert_{E'}\int_J |a(t)|h(s(t);E)\,\mathrm{d}t .
\end{align*}
Thus $G\in E''=E$ with $\lVert G\rVert_E\le M\lVert f\rVert_E$. In particular
$G$ is finite almost everywhere, and $|Kf|\le G$ proves the assertion.
The same argument applied to the difference of two representatives
shows that the resulting operator is well defined. See also
\cite[Lemma~1.1]{AdP}.
\end{proof}

\begin{proposition}\label{prop:res}
Let $\beta_E-1<\Re w<\alpha_E$. Then $S_{E,w}\in L(E)$. For every
$\lambda\in\Lambda_E$, formula~\eqref{eq:SEinv} gives a two-sided
inverse of $\lambda I-S_E$.
\end{proposition}
\begin{proof}
Fix $\varepsilon>0$ sufficiently small that
\[
 0<\alpha_E-\varepsilon,\qquad \beta_E+\varepsilon<1,\qquad
 \beta_E-1+\varepsilon<\Re w<\alpha_E-\varepsilon .
\]
The limits \eqref{eq:Boyd} and local boundedness of the dilation norms give
\begin{equation}\label{eq:ht}
 h(t;E)\le C_\varepsilon
 \begin{cases}
 t^{-\beta_E-\varepsilon},&0<t\le1,\\
 t^{-\alpha_E+\varepsilon},&t\ge1 .
 \end{cases}
\end{equation}
The estimates for $\psi_w$ in the proof of Lemma~\ref{lem:Lp} give
\[
 \int_0^\infty|\psi_w(t)|h(t;E)\,\mathrm{d}t<\infty .
\]
Indeed, the integrals over $(0,1/2)$ and $(2,\infty)$ are bounded
by constant multiples of
\[
 \int_0^{1/2}\big(t^{-\beta_E-\varepsilon}
             +t^{\Re w-\beta_E-\varepsilon}\big)\,\mathrm{d}t,\qquad
 \int_2^\infty\big(t^{-1-\alpha_E+\varepsilon}
             +t^{\Re w-1-\alpha_E+\varepsilon}\big)\,\mathrm{d}t ,
\]
respectively. All exponents in the first integral are greater than
$-1$ and those in the second are less than $-1$. The middle integral
is finite since $\psi_w(1)=w$ by continuity. Lemma~\ref{lem:integral}
applied to \eqref{eq:K} gives
\[
 \lVert S_{E,w}-S_E\rVert_{L(E)}
       \le\frac{1}{\pi}\int_0^\infty|\psi_w(t)|h(t;E)\,\mathrm{d}t .
\]
Absolute convergence of the difference integral shows directly that
\eqref{eq:Sw} holds almost everywhere for every $f\in E$.

Now let $\lambda\in\Lambda_E$ and take $w=w(\lambda)$ from
\eqref{eq:branch}. We may choose $p,q$ so that
\[
 \max\{0,\Re w\}<1/q<\alpha_E\le\beta_E<1/p<\min\{1,1+\Re w\}.
\]
Then $1/r-1<\Re w<1/r$ for $r=p,q$. By Lemma~\ref{lem:Lp},
\eqref{eq:Lp-res} holds on both Lebesgue spaces. The operators agree
on their intersection by \eqref{eq:TS} and \eqref{eq:K}. Splitting each
element into its $L_p$ and $L_q$ components proves both identities on
$L_p+L_q$. By \eqref{eq:emb} and the boundedness just proved, the
identities restrict to $E$. Division by $\lambda^2-1$ now yields the
required inverse.
\end{proof}

\subsection{The spectrum of the dilation operator}
For $t\in\mathbb{R}$ let $\mathcal{D}(t)f(x)=f(e^{-t}x)=E_{e^{-t}}f(x)$.
We shall use the maximal differential operator
\begin{equation}\label{eq:A}
 A_E f(x)=-xf'(x),\qquad
 D(A_E)=\{f\in E:f\in\mathrm{AC}_{\mathrm{loc}}(\mathbb{R}_+),\ xf'\in E\},
\end{equation}
where local absolute continuity refers to a representative of $f$.
The Fatou property ensures that $E$ is an exact interpolation space
for $(L_1,L_\infty)$, see \cite[Section~1]{AdP}. It follows from
\cite[Remark~4.1 and Theorem~4.2]{AdP} that $A_E$ is closed and
\begin{equation}\label{eq:strip}
             \sigma(A_E)=\{z\in\mathbb{C}:\alpha_E\le\Re z\le\beta_E\}.
\end{equation}
Here $z\in\rho(A_E)$ means that $zI-A_E:D(A_E)\to E$ is bijective
with inverse bounded on $E$. This formulation also applies when
$D(A_E)$ fails to be dense. In particular, strong continuity of
$\mathcal{D}(t)$ on $E$ is unnecessary.

To relate \eqref{eq:strip} to the spectrum of $S_E$, we construct a
bounded operator $Q_z$ whose range is contained in $D(A_E)$. In
logarithmic coordinates its kernel is a primitive, with an exponential
factor, of the kernel of $S$. The singularity of this primitive at zero
is only logarithmic.

\begin{lem}\label{lem:fact}
For every $z$ with $0<\Re z<1$ there exists $Q_z\in L(E)$ such that
\begin{equation}\label{eq:fact}
          Q_z E\subset D(A_E),\qquad
          (A_E-zI)Q_z=S_E-F(z)I .
\end{equation}
\end{lem}
\begin{proof}
Put $k(t)=1/(\pi i(1-e^t))$ for $t\ne0$. Substituting $y=xe^{-t}$
in \eqref{eq:TS}, we obtain, for $f\in C_c^\infty(\mathbb{R}_+)$,
\[
       Sf(x)=\operatorname{p.v.}\int_{\mathbb{R}} k(t)(\mathcal{D}(t)f)(x)\,\mathrm{d}t .
\]
For the fixed $z$ in the statement define
\begin{equation}\label{eq:qz}
 q_z(t)=
 \begin{cases}
 -e^{-zt}\displaystyle\int_{-\infty}^t e^{zs}k(s)\,\mathrm{d}s,&t<0,\\[2mm]
  e^{-zt}\displaystyle\int_t^\infty e^{zs}k(s)\,\mathrm{d}s,&t>0 .
 \end{cases}
\end{equation}
We verify the three assertions needed to pass from this kernel to
\eqref{eq:fact}.

\smallskip
\noindent\emph{Boundedness of $Q_z$.}
The function $k$ is bounded near $-\infty$, is $O(e^{-t})$ at
$+\infty$ and satisfies $k(t)=-1/(\pi i t)+O(1)$ near zero. Writing
$c=\Re z$, the two tail bounds for $q_z$ follow by integrating
$e^{cs}$ on $(-\infty,t)$ and $e^{(c-1)s}$ on $(t,\infty)$,
respectively, and multiplying by $e^{-ct}$. Hence
\begin{equation}\label{eq:qzbound}
 |q_z(t)|\le C_z
 \begin{cases}
  1,&t\le-1,\\
  1+|\log|t||,&0<|t|<1,\\
  e^{-t},&t\ge1 .
 \end{cases}
\end{equation}
By \eqref{eq:ht}, for $0<\varepsilon<\min\{\alpha_E,1-\beta_E\}$,
\[
 \lVert \mathcal{D}(t)\rVert_{L(E)}\le C_\varepsilon
 \begin{cases}
  e^{(\alpha_E-\varepsilon)t},&t\le0,\\
  e^{(\beta_E+\varepsilon)t},&t\ge0.
 \end{cases}
\]
The product of this bound with \eqref{eq:qzbound} is integrable.
By Lemma~\ref{lem:integral},
\begin{equation}\label{eq:Qz}
       (Q_z f)(x)=\int_{\mathbb{R}} q_z(t)f(e^{-t}x)\,\mathrm{d}t
\end{equation}
defines a bounded operator on $E$.

\smallskip
\noindent\emph{The term at zero.}
Differentiating \eqref{eq:qz} away from zero gives
$q_z'+zq_z=-k$. To determine the distributional derivative, let
$\delta>0$ tend to zero. By \eqref{eq:qz} and the local estimate on
$k$, we have
\begin{align*}
 q_z(\delta)-q_z(-\delta)
 &=e^{-z\delta}\int_\delta^\infty e^{zs}k(s)\,\mathrm{d}s
   +e^{z\delta}\int_{-\infty}^{-\delta}e^{zs}k(s)\,\mathrm{d}s\\
 &=\int_{|s|>\delta}e^{zs}k(s)\,\mathrm{d}s
      +O(\delta|\log\delta|)\longrightarrow F(z)
\end{align*}
by Lemma~\ref{lem:mellin}. Indeed, each exponential prefactor differs
from one by $O(\delta)$, while each integral is $O(1+|\log\delta|)$.
For $\varphi\in C_c^\infty(\mathbb{R})$, the same estimate gives
\[
 q_z(\delta)\varphi(\delta)-q_z(-\delta)\varphi(-\delta)
                       \longrightarrow F(z)\varphi(0).
\]
Integrating by parts on the two components of $|t|>\delta$ we obtain
\begin{align*}
 \langle -q_z'-zq_z,\varphi\rangle
 &=\lim_{\delta\downarrow0}\left(
    \int_{|t|>\delta}k(t)\varphi(t)\,\mathrm{d}t
      -q_z(\delta)\varphi(\delta)+q_z(-\delta)\varphi(-\delta)\right)\\
 &=\langle\operatorname{p.v.} k,\varphi\rangle-F(z)\varphi(0).
\end{align*}
Thus, with $\delta_0$ denoting the unit mass at the origin,
\begin{equation}\label{eq:distr}
                -q_z'-zq_z=\operatorname{p.v.} k-F(z)\delta_0 .
\end{equation}

\smallskip
\noindent\emph{The domain of $A_E$.}
For $f\in C_c^\infty(\mathbb{R}_+)$ let $g(u)=f(e^u)$. Then
$Q_z f(e^u)=(q_z*g)(u)$ and $Sf(e^u)=((\operatorname{p.v.} k)*g)(u)$.
Convolving \eqref{eq:distr} with $g$ gives
\begin{equation}\label{eq:domain}
 -\frac{\mathrm d}{\mathrm du}\big[Q_z f(e^u)\big]
       =Sf(e^u)-F(z)f(e^u)+zQ_z f(e^u) .
\end{equation}
For arbitrary $f\in E$ choose $p,q$ as in \eqref{eq:pq} and write
$Y=L_p(\mathbb{R}_+)+L_q(\mathbb{R}_+)$. By \eqref{eq:qzbound} and
$\lVert \mathcal{D}(t)\rVert_{L_r\to L_r}=e^{t/r}$, formula~\eqref{eq:Qz} defines
compatible bounded operators on $L_r$ for $r=p,q$. In particular
$Q_z$ and $S$ are bounded on $Y$. Take $f_n\in C_c^\infty(\mathbb{R}_+)$
converging to $f$ in $Y$, by separately approximating each of its
two Lebesgue components.

Since $Y\hookrightarrow L_{1,\mathrm{loc}}(\mathbb{R}_+)$, the functions $f_n,Sf_n$
and $Q_z f_n$ converge locally in $L_1$ to $f,Sf$ and $Q_z f$,
respectively. The substitution $x=e^u$ preserves this local convergence
because $1/x$ is bounded on compact subintervals of $\mathbb{R}_+$. We may
therefore pass to the limit in \eqref{eq:domain} in the sense of
distributions. Its right-hand side belongs to $L_{1,\mathrm{loc}}(\mathbb{R})$,
so $u\mapsto Q_z f(e^u)$ has a locally absolutely continuous representative.
Returning to $x$, we get
\[
       -x(Q_z f)'(x)=S_E f(x)-F(z)f(x)+zQ_z f(x).
\]
The right-hand side belongs to $E$. This verifies both statements
in \eqref{eq:fact}.
\end{proof}

\begin{proof}[Proof of Theorem~\ref{thm:half}]
Proposition~\ref{prop:res} gives $\sigma(S_E)\subseteq\overline{\Gamma}_E$ together
with the resolvent formula. For the converse, take $z\in\sigma(A_E)$.
By \eqref{eq:strip}, $0<\Re z<1$. Suppose that $F(z)\in\rho(S_E)$
and let $B=(S_E-F(z)I)^{-1}$. By Lemma~\ref{lem:fact},
\[
           (A_E-zI)Q_z B=I.
\]
Thus $A_E-zI$ is surjective. To verify injectivity, let
$f\in D(A_E)$ satisfy $-xf'=zf$. The locally absolutely continuous
function $x^z f(x)$ has zero derivative almost everywhere, and hence
$f(x)=cx^{-z}$. By \eqref{eq:power} we have $S_E f=F(z)f$.
Invertibility of $S_E-F(z)I$ forces $f=0$. Therefore $Q_z B$ is a
bounded inverse of $A_E-zI$, contradicting $z\in\sigma(A_E)$.
It follows that $\Gamma_E=F(\sigma(A_E))\subseteq\sigma(S_E)$.
Taking closures includes the endpoints $-1$ and $1$ and completes
the proof.
\end{proof}

\section{Fine spectra of the Hilbert transforms}\label{sec:fine}

For completeness, we recall the convention for the spectral parts
used in \cite[Definition~2.5]{ATO}. If $B\in L(Y)$ and
$B_\lambda=\lambda I-B$, then
\begin{equation}\label{eq:finedef}
 \begin{aligned}
 \sigma_{\mathrm{pt}}(B)&=\{\lambda\in\mathbb{C}:\ker B_\lambda\ne\{0\}\},\\
 \sigma_{\mathrm{c}}(B)&=\{\lambda\in\mathbb{C}:\ker B_\lambda=\{0\},\
      \overline{\operatorname{Im} B_\lambda}=Y,\ \operatorname{Im} B_\lambda\ne Y\},\\
 \sigma_{\mathrm{r}}(B)&=\{\lambda\in\mathbb{C}:\ker B_\lambda=\{0\},\
      \overline{\operatorname{Im} B_\lambda}\ne Y\}.
 \end{aligned}
\end{equation}
By the bounded inverse theorem these sets are disjoint and their union
is $\sigma(B)$. We shall first determine the point spectrum, for which
the Fatou property and non-trivial Boyd indices suffice.

\subsection{Eigenfunctions on the two intervals}

The formula for $\sigma_{\mathrm{pt}}(T_X)$ below is the power function form of
\cite[Lemma~3.2 and Proposition~3.3]{COR}. To obtain a corresponding
criterion on the half-line, it is necessary to show that the powers
appearing in \eqref{eq:power} account for every eigenfunction of $S_E$.
The following observation permits us to use J\"orgens' theorem for
this purpose.

\begin{lem}\label{lem:V}
Let $1<p<q<\infty$ and $1<r<\min\{p,q'\}$, where $q'=q/(q-1)$.
The map $V$ given by
\begin{equation}\label{eq:V}
 (Vf)(u)=\frac{\sqrt2}{1-u}\,
            f\left(\frac{1+u}{1-u}\right),\qquad -1<u<1,
\end{equation}
is a bounded injection from $L_p(\mathbb{R}_+)+L_q(\mathbb{R}_+)$ into $L_r(\mathcal{I})$
and satisfies
\begin{equation}\label{eq:TV}
                  T_r Vf=V Sf,\qquad f\in L_p(\mathbb{R}_+)+L_q(\mathbb{R}_+).
\end{equation}
\end{lem}
\begin{proof}
On measurable functions $V$ is the inverse of the change of variable
$U$ in \eqref{eq:U}. In particular $V$ is injective. By substitution
$u=(x-1)/(x+1)$ we have
\[
 \lVert Vf\rVert_{L_r(\mathcal{I})}^r
       =2^{1-r/2}\int_0^\infty |f(x)|^r(1+x)^{r-2}\,\mathrm{d}x .
\]
For $s=p$ or $s=q$, we have $r<s$ and $r<s'=s/(s-1)$. By H\"older's
inequality the integral is at most
\[
 \lVert f\rVert_{L_s}^r
      \left(\int_0^\infty(1+x)^{(r-2)s/(s-r)}\,\mathrm{d}x\right)^{(s-r)/s}.
\]
The last integral converges since $(r-2)s/(s-r)<-1$ is equivalent
to $r<s'$. Hence $V$ is bounded from both $L_p$ and $L_q$ into $L_r$.
The assertion for their sum follows by taking the infimum over all
decompositions $f=f_p+f_q$.

If $f\in C_c^\infty(\mathbb{R}_+)$, then $Vf\in C_c^\infty(\mathcal{I})$, and
\eqref{eq:TV} follows from \eqref{eq:intertwine}. Both sides define
bounded maps from $L_p+L_q$ into $L_r(\mathcal{I})$. Density of
$C_c^\infty(\mathbb{R}_+)$ in the sum proves the result.
\end{proof}

\begin{proposition}\label{prop:eig}
For the spaces $X(\mathcal{I})$ and $E(\mathbb{R}_+)$ of Theorems~\ref{thm:finite}
and~\ref{thm:half}, respectively, we have
\begin{align}
 \sigma_{\mathrm{pt}}(T_X)&=\{\lambda\in\mathcal{A}:t^{-a_\lambda}\in\overline{X}\},
                                      \label{eq:pointT}\\
 \sigma_{\mathrm{pt}}(S_E)&=\{\lambda\in\mathcal{A}:x^{-\theta(\lambda)}\in E\}.
                                      \label{eq:pointS}
\end{align}
Every non-zero eigenspace is one-dimensional. Its spanning function
is $\xi_\lambda$ for $T_X$ and $x^{-z_\lambda}$ for $S_E$.
\end{proposition}
\begin{proof}
By \eqref{eq:emb} we have $X\hookrightarrow L_r(\mathcal{I})$ for some
$r>1$. Thus \eqref{eq:pointT} and the assertion on the dimension follow
from J\"orgens' theorem and \eqref{eq:mu-xi}.

Now assume $S_E f=\lambda f$ for a non-zero $f\in E$. Choose $p,q$
as in \eqref{eq:pq} for $E$, and then choose $r$ as in
Lemma~\ref{lem:V}. By \eqref{eq:emb} the lemma applies to $f$.
In particular $Vf\in L_r(\mathcal{I})$ is non-zero and
$T_r Vf=V S_E f=\lambda Vf$. J\"orgens' theorem implies that
$\lambda\in\mathcal{A}$ and $Vf=c\xi_\lambda$. A direct calculation gives
\[
 (U\xi_\lambda)(x)
 =\frac{\sqrt2}{1+x}
   \left(\frac{2x}{1+x}\right)^{-z_\lambda}
   \left(\frac{2}{1+x}\right)^{z_\lambda-1}
 =\frac{1}{\sqrt2}\,x^{-z_\lambda}.
\]
It follows that $f$ is a multiple of $x^{-z_\lambda}$ and hence
$x^{-\theta(\lambda)}\in E$. Conversely, this membership implies
$x^{-z_\lambda}\in E$ since the two functions have the same modulus.
By \eqref{eq:power}, $S_E(x^{-z_\lambda})=F(z_\lambda)x^{-z_\lambda}$
and $F(z_\lambda)=\lambda$. This proves \eqref{eq:pointS}.
\end{proof}

The target of $V$ in Lemma~\ref{lem:V} is $L_r(\mathcal{I})$. The argument
uses injectivity to transfer the eigenvalue equation. It gives no
isomorphism of $E$ onto $X$, so the spectra in \eqref{eq:finite} and
\eqref{eq:half} may differ.

\subsection{The residual and continuous spectra}

We next identify the adjoints. The point that requires attention here
is that the associate space of a space with order continuous norm
may itself have a norm which fails to be order continuous.

\begin{lem}\label{lem:dual}
Let $Y$ be $X(\mathcal{I})$ or $E(\mathbb{R}_+)$, and let $B_Y$ stand for the
corresponding operator in \eqref{eq:TS}. If $Y$ has order continuous
norm, then under the bilinear pairing of Section~\ref{sec:prelim}
we have $B_Y^*=-B_{Y'}$.
\end{lem}
\begin{proof}
For $1<s<\infty$, antisymmetry of the kernel and symmetric deletion
of the diagonal give
\begin{equation}\label{eq:skew}
          \int_\Omega (Bf)g=-\int_\Omega f(Bg),
          \qquad f\in L_s,\quad g\in L_{s'}.
\end{equation}
Indeed one first changes the order of integration for the truncated
kernel on two compactly supported smooth functions. The principal
values on their supports follow by subtracting the value of the
function on the diagonal. Boundedness of $B$ on both Lebesgue spaces
and density give \eqref{eq:skew}.

Choose $p,q$ as in \eqref{eq:pq} for $Y$. The inclusion
$L_p\cap L_q\hookrightarrow Y$ implies
$Y'\hookrightarrow L_{p'}+L_{q'}$. For $f\in L_p\cap L_q$ and $g\in Y'$,
write $g=g_1+g_2$ with $g_1\in L_{p'}$, $g_2\in L_{q'}$. Applying
\eqref{eq:skew} to the two terms proves the identity for $f$ and $g$.
Since the Boyd indices of $Y'$ are non-trivial, $B_{Y'}$ is bounded.
Bounded functions with support of finite measure are dense in $Y$ by
order continuity and belong to $L_p\cap L_q$. Passing to the limit in
$f$ alone and using $Y^*=Y'$ proves the assertion.
\end{proof}

\begin{thm}\label{thm:fine}
Let $X$ and $E$ satisfy the assumptions of Theorems~\ref{thm:finite}
and~\ref{thm:half}, respectively.
\begin{enumerate}
\item[\textup{(i)}] If $X$ has order continuous norm, then
\begin{align*}
 \sigma_{\mathrm{r}}(T_X)&=\{\lambda\in\mathcal{A}:t^{-a_\lambda}\in\overline{X'}\},\\
 \sigma_{\mathrm{c}}(T_X)&=\{-1,1\}\cup
   \{\lambda\in\mathcal L_{\delta_X}\cap\mathcal{A}:
            t^{-a_\lambda}\notin\overline{X},\ t^{-a_\lambda}\notin\overline{X'}\}.
\end{align*}
\item[\textup{(ii)}] If $E$ has order continuous norm, then
\begin{align*}
 \sigma_{\mathrm{r}}(S_E)&=\{\lambda\in\mathcal{A}:x^{-(1-\theta(\lambda))}\in E'\},\\
 \sigma_{\mathrm{c}}(S_E)&=\{-1,1\}\cup
  \{\lambda\in\Gamma_E:x^{-\theta(\lambda)}\notin E,\
                  x^{-(1-\theta(\lambda))}\notin E'\}.
\end{align*}
\end{enumerate}
Together with \eqref{eq:pointT} and \eqref{eq:pointS} these formulas
give the fine spectra without requiring equal Boyd indices.
\end{thm}
\begin{proof}
By the Hahn--Banach theorem and Lemma~\ref{lem:dual},
\begin{equation}\label{eq:dense}
 \overline{\operatorname{Im}(\lambda I-B_Y)}\ne Y
 \quad\Longleftrightarrow\quad
 \ker(\lambda I+B_{Y'})\ne\{0\}
 \quad\Longleftrightarrow\quad
 -\lambda\in\sigma_{\mathrm{pt}}(B_{Y'}).
\end{equation}
For $\lambda\in\mathcal{A}$, $z_{-\lambda}=1-z_\lambda$, so
$a_{-\lambda}=a_\lambda$ and
$\theta(-\lambda)=1-\theta(\lambda)$. Applying Proposition~\ref{prop:eig}
to $X'$ and $E'$ gives exactly the two membership conditions in the
formulas for the residual spectra.

It remains to check injectivity at the parameters satisfying these
conditions. In the finite case, simultaneous membership of
$t^{-a_\lambda}$ in $\overline{X}$ and $\overline{X'}$ would give
$\int_0^2 t^{-2a_\lambda}\,\mathrm{d}t<\infty$ by the associate space inequality.
This is impossible since $a_\lambda\ge1/2$. In the half-line case the
corresponding product is $x^{-\theta(\lambda)}x^{-(1-\theta(\lambda))}
=x^{-1}$, also non-integrable. Thus \eqref{eq:dense} always implies
injectivity in the two cases at hand.

Finally $\pm1$ belong to both full spectra. By
Proposition~\ref{prop:eig} neither endpoint is an eigenvalue on the
given spaces or on their associates. Hence at these points the range
is dense and the operator is injective. Surjectivity would imply
bounded invertibility, which is impossible at a spectral point.
Removing the point and residual spectra from \eqref{eq:finite} and
\eqref{eq:half} proves the remaining assertions.
\end{proof}

For the finite transform the residual criterion above agrees with
\cite[Propositions~6.2--6.4]{COR}. The use of Theorem~\ref{thm:finite}
identifies the continuous part throughout the region even for unequal
indices. In the absence of order continuity the Banach dual can contain
functionals outside the associate space. In that setting
Proposition~\ref{prop:eig} still applies, while \eqref{eq:dense}
requires separate justification.

\section{Consequences and examples}\label{sec:examples}
\subsection{The geometry of the spectra}
Write $\lambda=u+iv$. Since
\[
      q(\lambda)=\frac{u^2+v^2-1-2iv}{(u-1)^2+v^2},
\]
the inequality $\kappa(\lambda)\ge d$ for $0<d<1/2$ gives
\begin{equation}\label{eq:geom}
 \mathcal L_d=\{u+iv:u^2+v^2-2|v|\cot(2\pi d)\le1\}.
\end{equation}
Indeed, when $v\ne0$, the cotangent of $|\operatorname{Arg} q(\lambda)|$ equals
$(u^2+v^2-1)/(2|v|)$, and the cotangent is decreasing on $(0,\pi)$.
For $v=0$ one obtains the segment $[-1,1]$ including its endpoints.

\begin{figure}[htbp]
\centering
\setlength{\unitlength}{1bp}
\begin{picture}(341,252)
\small
\put(33,245){\makebox(0,0){Boyd indices}}
\put(132,245){\makebox(0,0){Finite interval $(-1,1)$}}
\put(273,245){\makebox(0,0){Half-line $(0,\infty)$}}
\put(33,172){\makebox(0,0){$\alpha=\beta=\tfrac14$}}
\put(33,51){\makebox(0,0){$\begin{gathered}
  \alpha=\tfrac14\\[-1pt]\beta=\tfrac23
\end{gathered}$}}
\put(132,51){%
  \ifdefined\pdfliteral\pdfliteral
  \else\ifdefined\pdfextension\pdfextension literal\else\special\fi\fi
  {\ifdefined\XeTeXversion pdf:literal\space\fi
    q 0 0 .31 RG .84 .898 .912 rg 1.05 w 1 J
    -42 0 m -42 -23.196 -23.196 -42 0 -42 c 23.196 -42 42 -23.196 42 0 c
    42 23.196 23.196 42 0 42 c -23.196 42 -42 23.196 -42 0 c h B
    q 1 0 0 1 0 121 cm
    -42 0 m -42 -23.196 -23.196 -42 0 -42 c 23.196 -42 42 -23.196 42 0 c
    42 23.196 23.196 42 0 42 c -23.196 42 -42 23.196 -42 0 c h B
    Q
    q 1 0 0 1 141 0 cm
    -42 0 m -42 -23.196 -23.196 -42 0 -42 c 23.196 -42 42 -23.196 42 0 c
    33.337 15.005 17.326 24.249 0 24.249 c
    -17.326 24.249 -33.337 15.005 -42 0 c h B
    1 0 0 1 0 121 cm
    -42 0 m -42 -23.196 -23.196 -42 0 -42 c 23.196 -42 42 -23.196 42 0 c S
    Q Q
  }%
}
\multiput(132,51)(141,0){2}{\begin{picture}(0,0)
  \multiput(0,0)(0,121){2}{\begin{picture}(0,0)
    \put(0,0){%
      \ifdefined\pdfliteral\pdfliteral
      \else\ifdefined\pdfextension\pdfextension literal\else\special\fi\fi
      {\ifdefined\XeTeXversion pdf:literal\space\fi
        q .4 G .38 w -60 0 m 60 0 l 0 -51 m 0 55 l S
        57 1.4 m 60 0 l 57 -1.4 l -1.4 52 m 0 55 l 1.4 52 l S
        0 0 .31 RG 3.3 w 1 J -42 0 m -42 0 l 42 0 m 42 0 l S Q
      }%
    }
    \put(62,0){\makebox(0,0)[l]{$u$}}
    \put(2,55){\makebox(0,0)[l]{$v$}}
    \put(-44,-6){\makebox(0,0)[r]{$-1$}}
    \put(2,-6){\makebox(0,0)[l]{$0$}}
    \put(44,-6){\makebox(0,0)[l]{$1$}}
  \end{picture}}
\end{picture}}
\end{picture}
\caption{Spectra in the plane $\lambda=u+iv$ for two choices of Boyd
indices. Shading includes the interior. The finite spectrum is the
closed unit disk in both rows. The half-line spectrum changes from
the lower semicircle to the closed region bounded by
$\overline{\Gamma}_{1/4}$ and $\overline{\Gamma}_{2/3}$.}\label{fig:compare}
\end{figure}
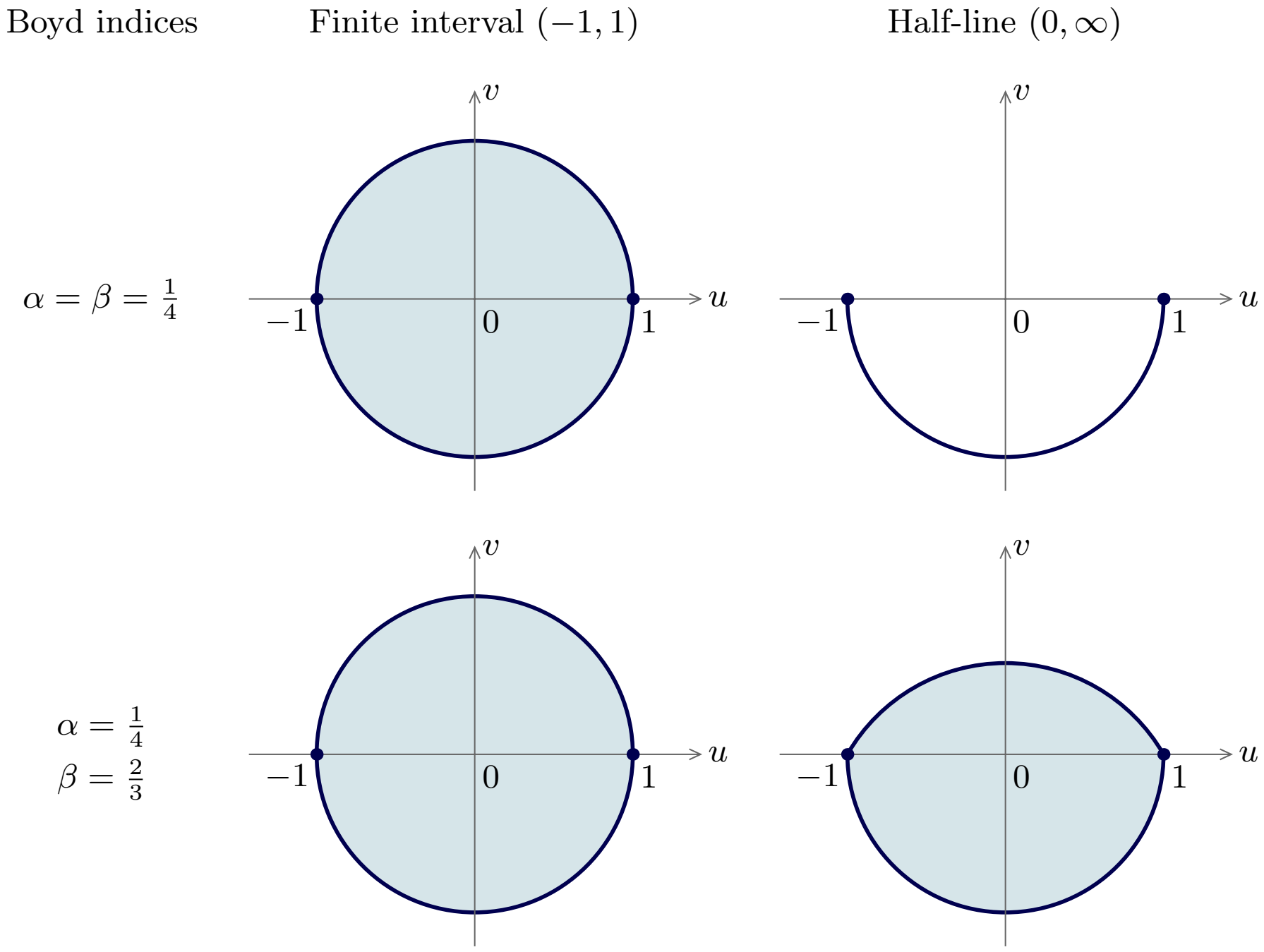

For $0<c<1$, a parametrization of $\Gamma_c$ from $-1$ to $1$ is
\begin{equation}\label{eq:arc}
 \lambda_c(t)=F(c-it)=
 \frac{\sinh(2\pi t)-i\sin(2\pi c)}
      {\cosh(2\pi t)-\cos(2\pi c)},\qquad t\in\mathbb{R} .
\end{equation}
If $c\ne1/2$ this is the arc of the circle
\[
             u^2+\big(v+\cot(2\pi c)\big)^2=\csc^2(2\pi c)
\]
which passes through $-i\cot(\pi c)$. If $c=1/2$ the parametrization
reduces to $\tanh(\pi t)$. It follows from
Theorems~\ref{thm:finite} and~\ref{thm:half} that the interval of
parameters for $S_E$ is $[\alpha_E,\beta_E]$, whereas for $T_X$ it
is $[\delta_X,1-\delta_X]$. The latter is the smallest interval
containing $[\alpha_X,\beta_X]$ and invariant under $c\mapsto1-c$.
Figure~\ref{fig:compare} illustrates this distinction.

\begin{corollary}\label{cor:0}
For every $X$ and $E$ as above,
\[
 0\in\sigma(T_X),\qquad
 0\in\rho(S_E)\quad\Longleftrightarrow\quad
          \beta_E<1/2\quad\text{or}\quad \alpha_E>1/2 .
\]
If $\beta_E<1/2$ then $S_E^{-1}=S_{E,-1/2}$, and if $\alpha_E>1/2$
then $S_E^{-1}=S_{E,1/2}$.
\end{corollary}
\begin{proof}
Since $q(0)=-1$, we have $\theta(0)=\kappa(0)=1/2$. The spectral
assertions follow from \eqref{eq:finite} and \eqref{eq:half}.
In the first invertible case \eqref{eq:branch} gives $w(0)=-1/2$,
and in the second it gives $w(0)=1/2$. Now \eqref{eq:SEinv} and
$R(0,S_E)=-S_E^{-1}$ give the stated inverses.
\end{proof}

\subsection{The Lorentz spaces}
In the weak Lorentz space, order continuity is unavailable.
The following lemma treats the two endpoints directly. It also
illustrates how a non-dense range can be detected without representing
the whole dual of $L_{p,\infty}$.

\begin{lem}\label{lem:weak}
Let $1<p<\infty$. Both $-1$ and $1$ belong to the residual spectrum
of $S_{p,\infty}$ on $\mathbb{R}_+$ and of $T_{p,\infty}$ on $\mathcal{I}$.
\end{lem}
\begin{proof}
Write $\Omega=\mathbb{R}_+$ or $\mathcal{I}$ and let $B$ be the corresponding
transform. Fix $\lambda\in\{-1,1\}$. By Proposition~\ref{prop:eig},
$\lambda I-B$ is injective. We shall exhibit a sequence of bounded
functionals which converges to zero on the closure of its range and
takes a fixed non-zero value at one element of $L_{p,\infty}(\Omega)$.

Let $\mathcal H$ denote the whole-line transform with the same kernel
as in \eqref{eq:TS}. With our Fourier convention it has multiplier
$\operatorname{sgn}\xi$, since
$(\pi i)^{-1}\operatorname{p.v.}\int_{\mathbb{R}} e^{i\xi t}\,\mathrm{d}t/t=\operatorname{sgn}\xi$.
Fix a non-zero real $\eta\in C_c^\infty(1,2)$ and put
\[
 h_n(x)=e^{-i\lambda nx}\eta(x),\qquad
 k_n=(\lambda I+\mathcal H)h_n,\qquad n\ge1.
\]
We first show that $\lVert k_n\rVert_{L_{p',1}(\mathbb{R})}\to0$. Indeed,
\[
 \widehat{k_n}(\xi)=(\lambda+\operatorname{sgn}\xi)
                        \widehat\eta(\xi+\lambda n).
\]
The factor in parentheses vanishes for $\lambda\xi<0$, and on the
opposite half-axis $|\xi+\lambda n|\ge n$. By Plancherel's theorem
$\lVert k_n\rVert_2\to0$. Take $1<a<\min\{2,p'\}$ and
$\max\{2,p'\}<b<\infty$. Boundedness of $\mathcal H$ on $L_a$ and
$L_b$ and $|h_n|=|\eta|$ give
\[
 k_n^*(t)\le\min\{C_a t^{-1/a},\ \lVert k_n\rVert_2t^{-1/2},\
                                      C_b t^{-1/b}\}.
\]
After multiplication by $t^{1/p'}$, the last bound is integrable
against $\mathrm{d}t/t$ near zero using $b$, and near infinity using
$a$. The middle term gives pointwise convergence to zero. Dominated
convergence in \eqref{eq:lorentz} proves the assertion.

Set $g_n(x)=2^{n/p'}h_n(2^nx)$. Its support lies in the interval
$(2^{-n},2^{1-n})\subset\Omega$. These intervals are pairwise disjoint.
By homogeneity of the kernel, $(\lambda I+B)g_n$ is the restriction
to $\Omega$ of $2^{n/p'}k_n(2^nx)$. Dilation of the Lorentz norm yields
\[
 \sup_n\lVert g_n\rVert_{L_{p',1}(\Omega)}<\infty,\qquad
 \lVert (\lambda I+B)g_n\rVert_{L_{p',1}(\Omega)}
       \le\lVert k_n\rVert_{L_{p',1}(\mathbb{R})}\longrightarrow0 .
\]
Applying Lemma~\ref{lem:dual} to $L_{p',1}(\Omega)$, whose associate
is $L_{p,\infty}(\Omega)$, gives for each $u\in L_{p,\infty}(\Omega)$
\[
 \int_\Omega [(\lambda I-B)u]g_n
       =\int_\Omega u[(\lambda I+B)g_n]\longrightarrow0 .
\]
Uniform boundedness of the functionals $v\mapsto\int_\Omega vg_n$
extends the convergence to the norm closure of the range.

On the other hand, let
\[
              f(x)=\sum_{n=1}^\infty
                     2^{n/p}\overline{h_n(2^n x)} .
\]
Disjointness gives $|f(x)|\le C x^{-1/p}$ on $(0,1)$ and $f=0$
elsewhere, so $f\in L_{p,\infty}(\Omega)$. Yet for every $n$,
\[
       \int_\Omega f(x)g_n(x)\,\mathrm{d}x
          =\int_1^2|\eta(t)|^2\,\mathrm{d}t>0 .
\]
This excludes $f$ from the closure of the range and proves the lemma.
\end{proof}

The following corollary recovers the spectral description in
\cite[Theorem~4.6 and Remark~7.11]{COR} for the finite interval
and the arc and resolvent formulas of
\cite[Theorem~3.1 and Corollary~3.2]{ATO} with the convention
of \eqref{eq:TS}. It also describes the role of the second Lorentz
index in the half-line eigenvalue problem.

\begin{corollary}\label{cor:Lpq}
Let $1<p<\infty$ and $1\le q\le\infty$. Then
\begin{align*}
 \sigma(T_{p,q})&=\mathcal R_p=\mathcal L_{\min\{1/p,\,1-1/p\}},\\
 \sigma(S_{p,q})&=\overline{\Gamma}_{1/p}
  =\{-1,1\}\cup\left\{\lambda\ne\pm1:
      \frac{1}{2\pi}\operatorname{Arg}_+\frac{\lambda+1}{\lambda-1}=\frac1p\right\}.
\end{align*}
For $\lambda\in\rho(S_{p,q})$, formula~\eqref{eq:SEinv} holds with
$1/p-1<\Re w(\lambda)<1/p$. The following table gives the fine spectra on $\mathbb{R}_+$.
\[
\begin{array}{>{\rule[-4pt]{0pt}{15pt}}c@{\qquad}ccc}
 \hline
 q & \sigma_{\mathrm{pt}}(S_{p,q})&\sigma_{\mathrm{r}}(S_{p,q})&\sigma_{\mathrm{c}}(S_{p,q})\\
 \hline
 1 &\varnothing&\Gamma_{1/p}&\{-1,1\}\\
 1<q<\infty &\varnothing&\varnothing&\overline{\Gamma}_{1/p}\\
 \infty &\Gamma_{1/p}&\{-1,1\}&\varnothing\\
 \hline
\end{array}
\]
\end{corollary}
\begin{proof}
Both Boyd indices of $L_{p,q}$ are $1/p$ on the two intervals
\cite{BS}. Theorems~\ref{thm:finite} and~\ref{thm:half} give the
full spectra and the resolvent. If $\lambda\in\Gamma_{1/p}$,
the modulus of the half-line eigenfunction candidate is $x^{-1/p}$.
Its decreasing rearrangement on $\mathbb{R}_+$ is $t^{-1/p}$. Thus
\[
 \int_0^\infty(t^{1/p}t^{-1/p})^q\frac{\mathrm{d}t}{t}=\infty\quad(q<\infty),
 \qquad \sup_{t>0}t^{1/p}t^{-1/p}=1 .
\]
This proves the point spectrum assertions by Proposition~\ref{prop:eig}.
For $q<\infty$ the norm is order continuous and the associate space
is $L_{p',q'}$ up to equivalence of norms, where
$1/p+1/p'=1/q+1/q'=1$ with $q'=\infty$ if $q=1$. The power in the
residual criterion is $x^{-1/p'}$. The same calculation for the
associate space shows that this power belongs to it precisely for
$q=1$. The table now follows from Theorem~\ref{thm:fine} for
$q<\infty$ and Lemma~\ref{lem:weak} for $q=\infty$.
\end{proof}

For example, on $\mathbb{R}_+$ all three spaces $L_{2,1}$, $L_2$ and
$L_{2,\infty}$ have spectrum $[-1,1]$. Every point of $(-1,1)$ is
residual in the first case, continuous in the second and an eigenvalue
in the third. The endpoints are continuous spectral values on
$L_{2,1}$ and $L_2$, and residual spectral values on $L_{2,\infty}$.

\subsection{Spaces with unequal Boyd indices}
The first example shows that even on reflexive spaces there can be a
difference in the spectral type of every point in an open disk.

\par\medskip
\noindent\refstepcounter{thm}\label{ex:disk}%
\textbf{Example \thethm.}\enspace
Let $\mathbb{D}=\{\lambda\in\mathbb{C}:|\lambda|<1\}$ and consider on $\mathbb{R}_+$ the spaces
\[
           E_+=L_{4/3}+L_4,\qquad E_\cap=L_{4/3}\cap L_4
\]
with the usual sum norm and maximum norm, respectively. We have
\[
\begin{array}{>{\rule[-4pt]{0pt}{15pt}}c@{\qquad}cccc}
 \hline
 E&\sigma(S_E)&\sigma_{\mathrm{pt}}(S_E)&\sigma_{\mathrm{r}}(S_E)&\sigma_{\mathrm{c}}(S_E)\\
 \hline
 E_+&\overline{\mathbb{D}}&\mathbb{D}&\varnothing&\partial\mathbb{D}\\
 E_\cap&\overline{\mathbb{D}}&\varnothing&\mathbb{D}&\partial\mathbb{D}\\
 \hline
\end{array}
\]
\begin{proof}
Both spaces are reflexive by the closed subspace and quotient
representations of the intersection and sum of two reflexive spaces.
They are associates of one another and have order continuous norms.
For $E_\cap$ the two Lebesgue norms give
$h(s;E_\cap)\le\max\{s^{-3/4},s^{-1/4}\}$. For $f=\chi_{(0,t)}$
the ratio of the norms of $E_s f$ and $f$ is
\[
       \frac{\max\{(t/s)^{3/4},(t/s)^{1/4}\}}
            {\max\{t^{3/4},t^{1/4}\}}.
\]
Letting $t$ tend first to zero and then to infinity proves the reverse
bound. Since $E_s^*=s^{-1}E_{1/s}$ in the integral pairing, we obtain
\[
 h(s;E_+)=s^{-1}h(1/s;E_\cap)=h(s;E_\cap)
             =\max\{s^{-3/4},s^{-1/4}\}.
\]
The indices are therefore $1/4$ and $3/4$. By \eqref{eq:lens},
\eqref{eq:half} and \eqref{eq:geom} the full spectrum in either case
is $\overline{\Gamma}_{[1/4,3/4]}=\overline{\mathbb{D}}$.

Let $0<c<1$. The decreasing function $x^{-c}$ belongs to
$L_{4/3}+L_4$ exactly when
\begin{equation}\label{eq:tails}
       \int_0^1 x^{-4c/3}\,\mathrm{d}x<\infty,\qquad
       \int_1^\infty x^{-4c}\,\mathrm{d}x<\infty .
\end{equation}
Indeed these conditions suffice by splitting at $1$. Conversely, a sum
$f=g+h$ with $g\in L_{4/3}$ and $h\in L_4$ belongs to $L_{4/3}(0,1)$.
On $(1,\infty)$, if $f=x^{-c}$, then $|f|\le1$. On the set
$|g|\ge |f|/2$ we have $|f|^4\le |f|^{4/3}\le 2^{4/3}|g|^{4/3}$,
and elsewhere $|f|^4\le16|h|^4$. This proves necessity in
\eqref{eq:tails}. Hence $x^{-c}\in E_+$ if and only if $1/4<c<3/4$.
No single power belongs to $E_\cap$, since it cannot be integrable
to the same positive power at zero and at infinity.

By \eqref{eq:theta}, $\lambda\in\mathbb{D}$ is equivalent to
$1/4<\theta(\lambda)<3/4$. This interval is invariant under
$c\mapsto1-c$. Proposition~\ref{prop:eig} and
Theorem~\ref{thm:fine} now give all entries of the table, including
the boundary.
\end{proof}

On a finite interval unequal Boyd indices can also produce a disk
consisting entirely of continuous spectral values.

\par\medskip
\noindent\refstepcounter{thm}\label{ex:pure}%
\textbf{Example \thethm.}\enspace
There exists a symmetric Banach function space $X$ on $\mathcal{I}$ with the
Fatou property and order continuous norm such that
\[
 \alpha_X=\frac14,\qquad \beta_X=\frac23,\qquad
 \sigma(T_X)=\sigma_{\mathrm{c}}(T_X)=\overline{\mathbb{D}} .
\]
\begin{proof}
We work on $(0,1)$ and transfer the norm to $\mathcal{I}$ by the affine
change of variable used in Section~\ref{sec:finite}. By
\cite[Theorem~1]{CKS}, applied with
\[
                 \frac14\le\frac13\le\frac35\le\frac23,
\]
there is a quasiconcave function $\varphi$ such that every symmetric
space $Y$ with fundamental function equivalent to $\varphi$ has lower
and upper Zippin indices $1/4$ and $2/3$ and satisfies
\begin{equation}\label{eq:incl}
 \inf\{p:L_p\hookrightarrow Y\}=3,\qquad
 \sup\{p:Y\hookrightarrow L_p\}=5/3 .
\end{equation}
Let $\psi$ be the least concave majorant of $\varphi$.
Then $\varphi\le\psi\le2\varphi$. Take the Lorentz space
$Y=\Lambda_\psi$ with norm
\[
 \lVert f\rVert_{\Lambda_\psi}=\int_0^1 f^*(t)\,\mathrm{d}\psi(t)
             =\int_0^\infty\psi(\mu_f(v))\,\mathrm{d}v .
\]
Its fundamental function is $\psi$ (see \cite[Section~2]{CKS}).
By \eqref{eq:incl} we have $L_4\hookrightarrow Y$, whence
$\psi(t)\le C t^{1/4}$ and $\psi(0+)=0$. The distribution function
formula, by monotone and dominated convergence respectively, gives
the Fatou property and order continuity of the norm.

For clarity, the Boyd indices in this example coincide with the Zippin
indices. Indeed, $\mu_{E_sf}(v)=\min\{1,\mu_f(v)/s\}$ for decreasing
$f\ge0$, and hence
\[
       h(s;Y)=\sup_{0<u\le1}
               \frac{\psi(\min\{1,u/s\})}{\psi(u)} .
\]
The upper estimate follows by integration in $v$ and
Lemma~\ref{lem:dil}, and the reverse estimate follows by taking
$f=\chi_{(0,u)}$. If $s<1$, the part $u>s$ contributes at most
$\psi(1)/\psi(s)$, already attained at $u=s$. The supremum thus equals
$\sup_{0<u\le\min\{1,s\}}\psi(u/s)/\psi(u)$, whose two logarithmic
limits in \eqref{eq:Boyd} are precisely the Zippin indices. Thus the transported space $X$ has
the required Boyd indices, and Theorem~\ref{thm:finite} gives
$\sigma(T_X)=\mathcal L_{1/4}=\overline{\mathbb{D}}$.

If $t^{-1/2}\in Y$, the estimate $f^*(t)\le t^{-1/2}\lVert f\rVert_2$
would imply $L_2\hookrightarrow Y$, contrary to \eqref{eq:incl}.
If $t^{-1/2}\in Y'$, the same argument gives
$L_2\hookrightarrow Y'$ and hence $Y\hookrightarrow L_2$, also
contrary to \eqref{eq:incl}. Since $a_\lambda\ge1/2$, neither space
contains $t^{-a_\lambda}$. These membership statements persist under
the affine rescaling. Proposition~\ref{prop:eig} and
Theorem~\ref{thm:fine} prove the assertion.
\end{proof}

Thus the disk in \eqref{eq:opening} also occurs as a purely continuous
spectrum. In $L_4(\mathcal{I})$ each point of its interior is residual,
since $t^{-a_\lambda}\in L_{4/3}(0,2)$ precisely when $a_\lambda<3/4$.
In Example~\ref{ex:pure} the same points are continuous spectral values.

\subsection*{Data availability}
No datasets were generated or analysed in this study.

\end{document}